\documentclass{amsart}
\usepackage{graphicx}
\usepackage[hidelinks]{hyperref}

\newtheorem{theorem}{Theorem}
\newtheorem{lemma}{Lemma}[section]

\theoremstyle{definition}
\newtheorem{definition}[lemma]{Definition}
\newtheorem{example}[lemma]{Example}
\newtheorem*{remark}{Remark}
\newtheorem*{notation}{Notation}

\numberwithin{equation}{section}

\newcommand{\R}{\mathbb R}
\newcommand{\dist}{\operatorname{dist}}
\newcommand{\Payoff}{\operatorname{Payoff}}
\newcommand{\D}{\mathcal D}

\newcommand{\ep}{\varepsilon}
\newcommand{\wt}{\widetilde}
\newcommand{\Tfin}{T_{\mathrm{fin}}}

\begin{document}

\title{Discrete-time optimal pursuit in reach-avoid games}

\author{Sergei Ivanov}

\address{Sergei Ivanov: St.~Petersburg Department
of V.~A.~Steklov Mathematical Institute
of the Russian Academy of Sciences,
27 Fontanka, St. Petersburg, Russia, 191023;
\newline
St.~Petersburg State University,
7--9 Universitetskaya Emb.,
St.~Petersburg, Russia, 199034}

\email{svivanov@pdmi.ras.ru}

\author{Evgeny Koshkin}
\address{
Evgeny Koshkin: Entroforce LLC,
16-ya Liniya V.O. 7,
St.~Petersburg, Russia, 199034;
\newline
St.~Petersburg Electrotechnical University ``LETI'',
ul. Professora Popova 5,
St.~Petersburg, Russia, 197022.}
\email{ekoshkin@entroforce.ru}

\begin{abstract}
We consider a classical differential game
where a team of $n$ pursuers plays against a single evader
who aims to reach a fixed target set in $\R^d$,
or at least to approach it as close as possible,
avoiding capture by the pursuers.
The capture is defined via
positive capture radii assigned to pursuers.
The target is convex
and each pursuer is no slower than the evader.
Such a game is winning for
the pursuers if and only if the naturally defined
evader's dominance region is disjoint from the target.

We study a variant of the game where the time
is discretized for the pursuers so that they can change
their directions only at certain predefined moments.
The evader's motion is not restricted.
We prove that, once the time discretization intervals
are below certain threshold, the game value stays
exactly the same as in the continuous setting.
The threshold does not depend on the initial position
and is determined by pursuers' speeds and capture radii.
An optimal strategy for pursuers is
a discrete variant of Isaacs' geometric method.
\end{abstract}


\maketitle

\section{Introduction}

In this paper we revisit a classical differential game
where a team of pursuers
defends a target set in the Euclidean plane or space
from a single evader.
We begin with a semi-formal description of the game.
Detailed definitions are given in Section~\ref{sec:the game}.

The game is played in a region $\Omega\subset\R^d$, $d\ge 2$.
There are two adversaries, one controls a team of $n$ \textit{pursuers},
denoted by $P_1,\dots,P_n$,
and the other controls an \textit{evader},~$E$.
The pursuers and the evader are represented by points in $\Omega$
that move freely with certain maximum speeds
$v_{P_1},\dots,v_{P_n}$ and $v_E$, resp.
The goal of $E$ is to navigate itself to
any point of a given target set $G\subset\Omega$,
avoiding capture by any of the pursuers along the way.
The capture is defined as follows:
each pursuer $P_i$ is endowed with a \textit{capture radius}
$r_i>0$,
and it captures $E$ if the distance between them
becomes no greater than~$r_i$.
If the evader cannot reach $G$,
it strives to approach $G$ as close as possible.
The pursuers' goals are opposite,
that is to either capture the evader or keep it off the target forever,
as far away from $G$ as they can.

The players know positions of each other at every time instant
and they choose their motions based on this information.
We do not expand on control-theoretic and game-theoretic details
of the formulation since they are not used in this paper.

We assume that the evader is ``slow''
in the sense that $v_E\le v_{P_i}$ for all~$i$.
The sets $\Omega$ and $G$ are assumed closed and convex.
The convexity of the target and  positivity
of the capture radii are essential for our results to hold.

The scenario described above is known
as a ``reach-avoid game'' or ``target defense game''.
It appears among basic examples in Isaacs' seminal book \cite{Isaacs1965}
and remains an active research topic,
see  e.g.\ \cite{Wang2022} for a survey of some recent developments.
The special case when $d=2$ and $G$ is the boundary of $\Omega$
is known as a ``lifeline game'' \cite[\S9.5]{Isaacs1965};
in this case the convexity assumption
is satisfied only if $\Omega$ is a half-plane.
However if the ``lifeline''
is a curve bounding a convex region in the plane,
$E$ is initially outside this region
and the pursuers are allowed to cross the curve,
the convexity can be restored by regarding
the whole region as the target.
Another suitable example from Isaacs' book
is ``football players'' \cite[\S6.8]{Isaacs1965}
where $\Omega$ is a rectangle
(more generally, any convex polygon)
and $G$ is one of its sides.

\subsection*{Winning positions and strategies}

Before stating our discrete-time results,
we discuss some known results about the continuous setting.
The basic question is which initial positions
are winning for each player.
Without the slow evader assumption
this question remains open.
In the case when all pursuers are strictly faster than the evader,
there is a solution \cite{DP1972,Huang2026}
which we briefly recall here.

A position (or state) of the game is a collection
$$
 \theta = (e,p_1,\dots,p_n) \in \Omega^{n+1} \subset (\R^d)^{n+1}
$$
of points $e,p_1,\dots,p_n\in\Omega$
where the evader and pursuers are located.
Assume that the evader is not captured instantly in $\theta$,
that is, $\|e-p_i\|>r_i$ for all $i=1,\dots,n$.
Define the evader's \textit{dominance region},
also known as the \textit{safe region} \cite{Isaacs1965} by
\begin{equation}\label{eq:Dtheta}
  \D(\theta) = \{ x\in\Omega: \|x-p_i\| \ge q_i\,\|x-e\| + r_i
  \text{ for all $i$}\}
\end{equation}
where
\begin{equation}\label{eq:qi}
 q_i=\frac{v_{P_i}}{v_E} \ge 1, \qquad i=1,\dots,n.
\end{equation}
The region $\D(\theta)$ is convex
and it is compact unless all speeds are equal,
see Section~\ref{sec:dominance}.

Suppose that the evader travels from $e$
to any point $x\in \D(\theta)$ along the segment $[e,x]$ at speed~$v_E$.
Then it is clear from \eqref{eq:Dtheta} that
the pursuers cannot capture $E$ before it arrives at~$x$.
Hence if $\D(\theta)\cap G\ne\emptyset$
then $E$ can win the game starting from~$\theta$
by going to any chosen point of $\D(\theta)\cap G$
along a straight line.
(We regard the situation where $E$ is captured exactly
at the moment of arrival to $G$ as an evader's win).
In the sequel we exclude this trivial case
and only consider initial positions
$\theta$ such that $\D(\theta)\cap G=\emptyset$.

Assume for now that $\Omega=\R^d$ and all $q_i>1$
(the case $q_i=1$ requires a special treatment).
Let $\theta_0$ be the initial position and $D_0=\D(\theta_0)$.
Then, as shown in \cite{DP1972} for $d=2$
and in \cite{Huang2026} for any $d\ge 2$,
the pursuers can play in such a way that
$E$ never leaves an arbitrarily chosen neighborhood of $D_0$.
Thus the position $\theta_0$ is winning for the pursuers
if and only if $D_0\cap G=\emptyset$.
Furthermore the game value,
defined in terms of the smallest distance from $E$ to~$G$
(see Section \ref{sec:the game})
equals the distance between the sets $D_0$ and $G$.

The above mentioned results do not require convexity of~$G$.
However in general the pursuers do not have
an optimal  strategy in the classical sense,
i.e., there is no continuous state feedback control law
ensuring the optimal game value to them.
If the pursuers have access to the evader's instant velocity
during the game, then
they can play optimally with
a strategy
(called the ``$\Pi$-strategy'' in \cite{DP1972})
where their controls are certain functions of
the position and the evader's velocity vector.
If the pursuers have only positional information,
they can approximate an optimal play with an arbitrarily small error.

\medskip

If $G$ is convex,
the pursuers have another strategy
known as \textit{Isaacs' geometric method}.
It is to always head towards the point nearest
to $G$ among the points of the evader's dominance region.
(The region and the point vary in the course of the game).
We call this nearest point the
\textit{Isaacs optimum point} (IOP).
Isaacs~\cite{Isaacs1965} suggested this strategy in a general context
and verified its optimality in some cases.

The IOP is a continuous function of a position
but it is not locally Lipschitz in general,
see Section \ref{sec:IOP}.
It is thus not clear whether the
ODE for the motion defined by the method
has a unique solution in all cases.
Putting this issue aside, one can show
(see \cite{LeeBakolas2024}) that
the strategy is optimal, in a suitable sense,
for an arbitrary convex target in $\R^d$.
More precisely, the game value function
is a viscosity solution of the Hamilton-Jacobi-Isaacs
equation associated to the game,
and the directions to the IOP solve
the respective min-max equation for generalized gradients.
In general, viscosity solutions do not provide
optimal strategies in the classical sense
but an approximation is always possible,
see~\cite{BEJ84}.

\subsection*{Discrete Isaacs' method}

Discretization of time is inherent to numerical simulations of processes
as well as in many real-world control systems.
One naturally wants to keep the approximation error
arising from discretization under control.
In this paper we address this problem for Isaacs' geometric method.

We consider a version of the game where the pursuers
are allowed to change their directions
only at certain predefined time moments $t_0, t_1, t_2, \dots$,
where $t_0$ is the start of the game.
Thus the pursuers' motion on each time interval $[t_k,t_{k+1}]$
must be decided at time~$t_k$
based on the position at that time.
The evader is not restricted by any discretization.

In this setting Isaacs' geometric method transforms to the
following discrete strategy.
At each moment $t_k$, the pursuers calculate
the IOP $x_k^*$ for the current position.
Then each pursuer goes towards $x_k^*$
along a straight line at its maximum speed.
This straight-line motion continues until time $t_{k+1}$
(unless a capture occurs before that)
and then the procedure is repeated.
We call this pursuers' strategy the
\textit{discrete Isaacs' method}
with break points~$\{t_k\}$.

The IOP may fail to exist in some positions if
all speeds are equal and $G$ is unbounded.
We extend the strategy to this case
with the idea that the IOP, when it does not exist,
can be located at infinity in some sense.
Then the pursuers head towards this
point at infinity instead of the IOP.
See Section \ref{sec:strategy} for formal definitions.

\medskip

Discrete time for the pursuers obviously benefits the evader.
Since the pursuers have to travel along fixed paths for some time,
the evader may take advantage of this and in some cases
turn a losing position into a winning one
(see e.g.\ Example~\ref{ex:longstep}).
One might expect that, if
the pursuers win by a very small margin then
similarly small discretization intervals
are required for them to keep winning in the discrete setting.
However this is not the case.
Our main result shows that,
once the intervals $t_{k+1}-t_k$
are below certain threshold,
the discrete Isaacs'  method yields exactly
the same game value as in the continuous game.
The precise statement is the following.

\begin{theorem}\label{thm:main}
Assume that the above game parameters satisfy our
standing assumptions:
$\Omega\subset\R^d$ and $G\subset\Omega$
are closed convex sets,
$r_1,\dots,r_n>0$,
and $v_{P_i}\ge v_E>0$ for all $i=1,\dots,n$.
Let $\{t_k\}_{k=0}^\infty$ be a sequence tending
to $+\infty$ and such that
\begin{equation}\label{eq:stepbound}
    0 < t_{k+1} - t_k < \min_{i=1,\dots,n} \frac{r_i}{v_{P_i}}
\end{equation}
for all $k$.
Let the game start at time $t_0$ from a position
$\theta_0$ such that $E$ is not captured instantly in $\theta_0$
and $D_0\cap G=\emptyset$ where
$D_0=\D(\theta_0)$, see \eqref{eq:Dtheta}.

Let the evader take any admissible path $e(t)$, $t\ge t_0$,
and the pursuers follow
the discrete Isaacs' method with break points~$\{t_k\}$,
see Definition \ref{d:strategy}.
Then the pursuers win and moreover
\begin{equation}\label{eq:mainthm}
  \dist(e(t),G) \ge \dist(D_0, G)
\end{equation}
for all $t\ge t_0$ until $E$ is captured.

If the initial position is such that
the distance between $D_0$ and $G$ is not attained,
then the inequality \eqref{eq:mainthm} is strict for all $t$,
including the capture moment if there is one.
\end{theorem}

The terms and notation used in the theorem
are defined in Section \ref{sec:prelim}.
The inequality \eqref{eq:mainthm} asserts that
the game payoff
(see Section \ref{sec:the game} for the definition)
is no less than $\dist(D_0, G)$.
On the other hand, the evader can guarantee
itself the payoff arbitrarily close to $\dist(D_0, G)$
by choosing a straight-line path to a suitable point of~$D_0$.
Thus the game value equals $\dist(D_0, G)$.

Unlike other strategies discussed above,
Isaac's geometric method does not confine the evader
in its initial dominance region.
However the distance between the dominance region and the target
is non-decreasing along the sequence $\{t_k\}$.
This can be seen from the proof of Theorem \ref{thm:main}.

\medskip

The rest of the paper is organized as follows.
In Section~\ref{sec:prelim} we fix notation
and formalize the game rules.
In Section \ref{sec:dominance} we revisit dominance regions,
collect their geometric properties,
and define the discrete Isaacs' method.
In Section~\ref{sec:mainproof}
we prove the key geometric Lemma \ref{l:pushD}
and deduce Theorem~\ref{thm:main} in the ``compact case''
where at least one pursuer is strictly faster than the evader
(or $G$ is bounded).
In Section~\ref{sec:noncompact}
we analyse the non-compact case
and finish the proof of Theorem~\ref{thm:main}.
In the end we illustrate some borderline cases of the game
in Example \ref{ex:longstep}

The proof of Theorem \ref{thm:main} is based on Euclidean geometry
and basic convex analysis.
The main idea for the compact case
is to inscribe the dominance region in
a family of Apollonius circles (or spheres if $d>2$)
and then show that during the next time interval
the dominance region is confined within
a certain subset of these circles,
see  Lemma \ref{l:apollonius intersection}, Lemma \ref{l:pushD}
and the proof of Lemma \ref{l:onestep}.

The proof for the non-compact case is more technical.
One of the difficult situations
(that cannot be resolved by passing to a limit from the compact case)
is when $D_0$ and $G$ are disjoint
but the distance between them is zero.
From such a position the evader
can reach an arbitrarily small distance from~$G$,
yet it cannot reach $G$ if the pursuers play as described
in Theorem~\ref{thm:main}.
The proof works by extending relevant inequalities
from the compact case and analysing their equality cases.

\section{Notation and preliminaries}\label{sec:prelim}

\subsection{Notation}

The following notation is used throughout the paper:

\begin{itemize}
\item
$\langle x, y\rangle$ is the scalar product
of vectors $x,y\in\R^d$.

\item
$\|\cdot\|$ is the Euclidean norm on $\R^d$,
$\|x\|=\sqrt{\langle x,x\rangle}$ for all $x\in\R^d$.

\item
The distance between sets $A,B\subset\R^n$ is defined by
$$
 \dist(A,B) = \inf \{ \|a-b\| : a\in A, \ b\in B \}.
$$
In particular, the distance from a point $x\in\R^d$ to a set $A\subset\R^d$ is
$$
 \dist(x,A) = \dist(\{x\},A) = \inf_{a\in A} \|x-a\| .
$$
If $A$ or $B$ is empty, we set  $\dist(A,B)=+\infty$.

\item
$B_r(x)$ and $\overline B_r(x)$, where $x\in\R^d$ and $r>0$,
denote the open and closed ball of radius $r$ centered at $x$.

\item
$\overline A$, $A^\circ$  and $\partial A$
are the closure, interior and
topological boundary of a set $A\subset\R^d$, resp.
The latter is defined by
$$
 \partial A = \overline A\setminus A^\circ .
$$

\item
$[x,y]$ is the straight line segment between points $x,y\in\R^d$:
$$
[x,y] = \{ sx+(1-s)y: s\in[0,1]\} .
$$

\item
$A_\infty$ is the asymptotic cone of a closed convex set $A\subset\R^d$,
see Section \ref{sec:strategy}.
\end{itemize}

\subsection{Game definition}\label{sec:the game}

The game is determined by
a playing field $\Omega\subset\R^d$,
a target $G\subset\Omega$,
speed bounds $v_E, v_{P_1}, \dots, v_{P_n}>0$,
and capture radii $r_1,\dots,r_n>0$.
We make the following assumptions:
\begin{enumerate}
\item
$\Omega$ is a closed convex set.
\item
$G$ is a nonempty closed convex subset of $\Omega$.
\item
$v_{P_i} \ge v_E$ for all $i=1,\dots,n$.
\end{enumerate}
The game parameters
$d$, $\Omega$, $G$, $n$, $r_i$, $v_E$,  $v_{P_i}$
are fixed for the rest of the paper.
We also fix the notation $q_i=\frac{v_{P_i}}{v_E}$
from~\eqref{eq:qi}.
The statement of Theorem \ref{thm:main} is invariant
under rescaling of the time,
hence one may assume that $v_E=1$ and thus $v_{P_i}=q_i$ for all~$i$.
We assume this in the proofs but occasionally employ the notation
$v_E$ and $v_{P_i}$ for clarity.
We also assume that $\Omega$ has a nonempty interior,
otherwise replace $\R^d$ by the affine hull of~$\Omega$.

The state space of the game is the set
$\Omega^{n+1}\subset(\R^d)^{n+1}$
of all possible positions $(e,p_1,\dots,p_n)$
where $e$ and $p_1,\dots,p_n$
are the evader's and pursuers' locations, resp.
A position $(e,p_1,\dots,p_n)$
is terminal if at least one of the following holds:
\begin{itemize}
\item [(T1)]
$E$ has reached the target: $e\in G$;
\item [(T2)]
$E$ is captured:
$\|e-p_i\|\le r_i$ for some $i\in\{1,\dots,n\}$.
\end{itemize}
The game starts at time $t_0$.
A game trajectory
is a Lipschitz path in $\Omega^{n+1}$ of the form
$$
 \Gamma(t) = (e(t), p_1(t), \dots, p_n(t)), \qquad t\ge t_0 ,
$$
satisfying the restrictions imposed by the speed bounds:
$$
 \|e(t) - e(t')\| \le v_E \, |t-t'|
$$
and
$$
 \|p_i(t) - p_i(t')\| \le v_{P_i} \, |t-t'|
$$
for all $t,t'\ge t_0$ and $i=1,\dots,n$.
We do not assume that $E$ is guided by any kind of control law.
In fact, $E$ is free to choose any $v_E$-Lipschitz path
and it may know the pursuers' strategy in advance.

The game terminates at the first moment $t_*\ge t_0$
when $\Gamma(t_*)$ satisfies (T1) or (T2).
We denote this moment $t_*$ by $\Tfin(\Gamma)$.
If $E$ has reached the target at time $t_*$
then this game trajectory is winning for the evader,
otherwise it is winning for the pursuers.
If the game never terminates,
we set $\Tfin(\Gamma)=\infty$
and say that the game is infinite.
Infinite games are winning for the pursuers.

This defines the ``game of kind'' in Isaacs' terminology.
To define the ``game of degree'' we introduce the payoff
\begin{equation}\label{eq:payoff}
  \Payoff(\Gamma)
  = \inf_{0\le t \le \Tfin(\Gamma)} \dist(e(t), G) .
\end{equation}
The evader strives to minimize the payoff and the pursuers team
strives to maximize it.
This payoff formalizes the idea that $E$
aims to approach $G$ as close as possible.
Though we are mainly interested in the game of kind,
the payoff enables a more fine-grained comparison
of pursuers' wins.

\begin{remark}
Solving the game of value is equivalent to solving a family
of games of kind.
Indeed, for any $\rho>0$ one has $\Payoff(\Gamma)\ge\rho$
if and only if for every $r\in(0,\rho)$ the trajectory $\Gamma$
is winning for pursuers in a modified game where the target set $G$
is replaced by its closed $r$-neighborhood.

This observation shows that Theorem \ref{thm:main} can be
extended to more general terminal payoff functions in place
of $\dist(\cdot,G)$,
provided the function has convex sublevel sets.
We leave this generalization to the reader.
\end{remark}

\section{Dominance regions}\label{sec:dominance}

In this section we collect properties
of dominance regions
and define the discrete Isaacs' method.
Various aspects of dominance regions
have been studied in a similar context,
see e.g.\ \cite{DP1972,Yan2021,Fu2023,Huang2025,Huang2026}.
Some of the facts below can be found in the literature but
we include the proofs for the sake of completeness and
to make sure that all cases are covered.

\subsection{Single pursuer case}\label{sec:single dominance}

We begin with the case of a single pursuer in the open space.
In this case the dominance region is determined
by the speed ratio $q=q_1$, the capture radius $r=r_1$
and the locations $e$ and $p=p_1$ of the players.
We denote by $D_{q,r}(e,p)$
the dominance region determined by
these parameters:

\begin{definition}\label{d:Dqr}
Let $q\ge 1$, $r>0$ and $e,p\in\R^d$ be such that $\|p-e\|>r$.
Define a set $D_{q,r}(e,p)\subset\R^d$ by
\begin{equation}\label{eq:Dqr}
    D_{q,r}(e,p) = \bigl\{ x \in \R^d  :
              \|x - p\| \ge q \, \|x - e\| + r \}.
\end{equation}
\end{definition}

\begin{figure}[ht]
\centering
\includegraphics[scale=0.6]{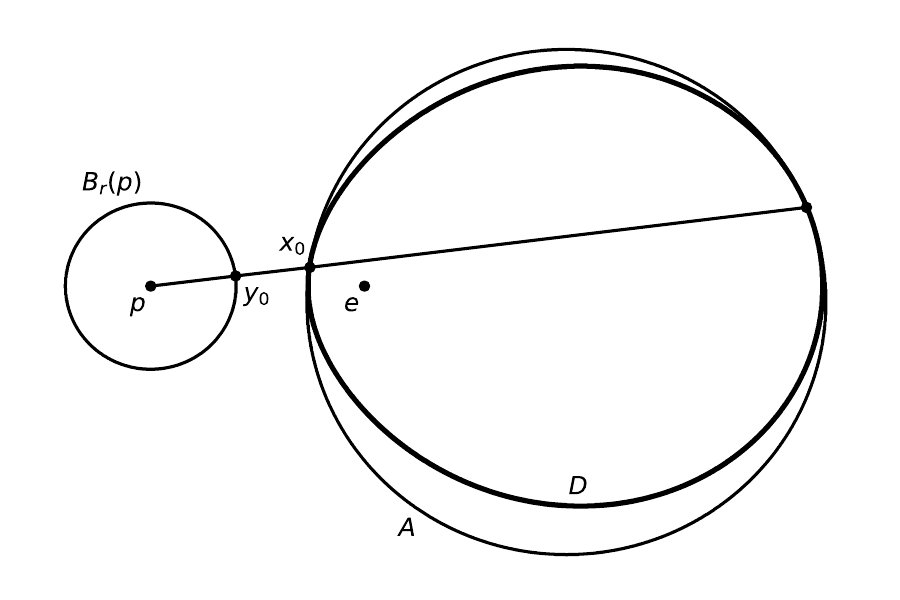}
\caption{Dominance region $D=D_{q,r}(e,p)$
and Apollonius region $A=A_q(e,y_0)$.}
\label{fig:Dqr}
\end{figure}

In the two-dimensional case $D_{q,r}(e,p)$ is bounded
by either a branch of a hyperbola (if $q=1$)
or a fourth order curve
known as a Cartesian oval (if $q>1$),
see Figure \ref{fig:Dqr}.
In general, $D_{q,r}(e,p)$ is bounded a smooth hypersurface
\begin{equation}\label{eq:boundary of Dqr}
 \partial D_{q,r}(e,p) = \bigl\{ x \in \R^d  :
              \|x - p\| = q \, \|x - e\| + r \}.
\end{equation}
Equation \eqref{eq:boundary of Dqr} and the
smoothness of $\partial D_{q,r}(e,p)$
follow from the straightforward fact that the function
$$
 x \mapsto \|x - p\| - q \, \|x - e\| - r, \qquad x\in\R^d,
$$
has a nonzero gradient at any point where it vanishes.

Note that $e$ belongs to the interior and $p$ to the complement
of $D_{q,r}(e,p)$.
Moreover
\begin{equation}\label{eq:ball outside}
  \dist(p, D_{q,r}(e,p)) > r.
\end{equation}
Indeed, \eqref{eq:Dqr} implies that $\|x-p\|\ge r$
for all $x\in D_{q,r}(e,p)$
and the equality is never attained since $\|x-e\|>r$.

\medskip

It is convenient to represent $D_{q,r}(e,p)$ as
the intersection of a family of Apollonius regions,
see Definition \ref{d:apollonius region} below.
Recall that for a pair of points $x,y\in\R^2$ and $q>1$,
the locus of points $z\in\R^2$ such that
$\frac{\|z-y\|}{\|z-x\|}=q$ is a circle,
known as the Apollonius circle.
For $q=1$, the similar locus
is the perpendicular bisector of $[x,y]$.
In higher dimensions
the same equation defines a round sphere or a hyperplane.

\begin{definition}\label{d:apollonius region}
Let $x\ne y\in\R^d$ and $q\ge 1$.
The \textit{Apollonius region}
$A_q(x,y)$ is the subset of $\R^d$ given by
\begin{equation}\label{eq:apollonius}
 A_q(x,y) = \{ z\in\R^d : \|z-y\| \ge q\,\|z-x\| \}.
\end{equation}
\end{definition}

As explained above, this region is either a ball (if $q>1$)
or half-space (if $q=1$).
In both cases $x\in A_q(x,y)$
and $y\in\R^d\setminus  A_q(x,y)$.

\begin{lemma}\label{l:apollonius intersection}
Let $q,r,e,p$ be as in Definition \ref{d:Dqr}
(in particular $\|p-e\|>r$).
Then
\begin{equation}\label{eq:apollonius intersection}
 D_{q,r}(e, p) = \bigcap_{y \in \overline B_r(p)} A_q(e, y) .
\end{equation}
\end{lemma}

\begin{proof}
Let $B=\overline B_r(p)$.
Since
$\dist(z, B) = \|z-p\| - r$
for all $z\in\R^d\setminus B$,
the definition
\eqref{eq:Dqr} can be rewritten as
$$
    D_{q,r}(e, p) = \bigl\{ z \in \R^d :
    \dist(z, B) \ge q\,\|z - e\| \bigr\},
$$
This is equivalent to \eqref{eq:apollonius intersection}
since $\dist(z, B) = \inf_{y\in B} \|z-y\|$.
\end{proof}

The next lemma provides more details on the relative position
of  $D_{q,r}(e, p)$ and some of the Apollonius regions
from \eqref{eq:apollonius intersection}.
It is illustrated on Figure \ref{fig:Dqr}.

\begin{lemma}\label{l:tangent sphere}
Let $q,r,e,p$ be as in Definition \ref{d:Dqr}, $D= D_{q,r}(e,p)$
and $x_0\in\partial D$.
Let $y_0$ be the point on $[p,x_0]$ such that $\|p-y_0\|=r$
(it exists due to \eqref{eq:ball outside}),
and let $A=A_q(e,y_0)$.
Then $D\subset A$ and $x_0 \in \partial A$.
Furthermore, $\partial D$ and $\partial A$
have a common tangent hyperplane at~$x_0$.
\end{lemma}

\begin{proof}
Since $y_0\in\overline B_r(p)$,
Lemma \ref{l:apollonius intersection} implies that $D\subset A$.
By \eqref{eq:boundary of Dqr} we have
$$
\|x_0 - p\| = q \, \|x_0 - e\| + r,
$$
hence
$$
\|x_0 - y_0\| = q \, \|x_0 - e\| .
$$
Therefore $x_0 \in \partial A$.

It remains to prove the last claim of the lemma.
It follows from the proven ones
and the fact that both boundaries $\partial D$ and $\partial A$ are smooth.
Indeed, define a function $f\colon\R^d\to\R$ as the signed
distance to $\partial A$
where the sign is negative inside $A$ and positive outside.
This function is smooth in a neighborhood of $\partial A$
and its gradient $\nabla f(x_0)$ at $x_0$
is the outward normal to $A$ at $x_0$.
Since $D\subset A$ and $x_0 \in \partial A$,
$f$ attains its minimum on $\partial D$ at $x_0$,
therefore $\nabla f(x_0)$ is orthogonal to
the tangent hyperplane to $\partial D$ at~$x_0$.
Thus the tangent hyperplanes
to $\partial A$ and $\partial D$ at~$x_0$ coincide.
\end{proof}

In the next lemma we give a short proof of the
strict convexity of dominance regions
(cf.~\cite[Lemma~4]{Yan2021}).

\begin{lemma}\label{l:strict convexity}
Let $q,r,e,p$ be as in Definition \ref{d:Dqr} and $D=D_{q,r}(e,p)$.
Then $D$ is strictly convex in the following sense:
for any $x,y\in D$ one has
$$
 [x,y] \setminus\{x,y\} \subset D^\circ.
$$
\end{lemma}

\begin{proof}
The convexity of $D$ follows from Lemma \ref{l:apollonius intersection}
since Apollonius regions (balls or half-spaces) are convex.

Suppose that $D$ is not strictly convex.
Then there exist $x,y\in D$ and $x_0\in\partial D$
such that $x_0\in[x,y]\setminus\{x,y\}$.
By Lemma \ref{l:tangent sphere} there exists
$y_0\in\overline B_r(p)$ such that
$x_0\in \partial A_q(e,y_0)$.
On the other hand,
Lemma \ref{l:apollonius intersection}
implies that $x,y\in  A_q(e,y_0)$.
If $q>1$, this contradicts the strict convexity
of the Euclidean ball $A_q(e, p_0)$.

It remains to handle the case $q=1$.
If $d=2$ or $d=3$ then $D$ is bounded by
a branch of a hyperbola or a sheet of a two-sheeted hyperboloid.
The strict convexity of these sets is well-known.
In higher dimensions the strict convexity
follows from the 3-dimensional case
since $p$, $e$ and $[x,y]$ are contained in
some 3-dimensional affine subspace.
\end{proof}

\subsection{Combined dominance region and IOP}\label{sec:IOP}

The definition \eqref{eq:Dtheta}
of the dominance region can be rewritten as
\begin{equation}\label{eq:combinedD}
 \D(\theta) = \Omega\cap \bigcap_{i=1}^n \D_i(\theta) .
\end{equation}
where $\theta=(e,p_1,\dots,p_n)$ is a position
where $E$ is not captured, and
\begin{equation}\label{eq:Di}
 \D_i(\theta) = D_{q_i,r_i}(e, p_i),
 \qquad i = 1,\dots,n,
\end{equation}
see Definition \ref{d:Dqr}.
If $E$ is captured in $\theta$, we set $\D(\theta)=\emptyset$.

Since $\Omega$ and $\D_i(\theta)$ are convex
(see Lemma \ref{l:strict convexity}),
\eqref{eq:combinedD} implies that $\D(\theta)$ is convex.
If $E$ is not captured in $\theta$
then $\D(\theta)$ contains $e$ and has a nonempty interior.
Indeed, $e\in \D_i(\theta)^\circ$ for all~$i$,
hence any interior point of $\Omega$ sufficiently close to $e$
is an interior point of $\D(\theta)$.

\begin{definition}\label{d:IOP}
A point $x^*\in \D(\theta)$ is
an \textit{Isaacs optimum point} (IOP)
for~$\theta$ if
\begin{equation}\label{eq:IOP}
 \dist(x^*, G) = \dist(\D(\theta), G) .
\end{equation}
\end{definition}

The next two lemmas establish the existence and uniqueness
of the IOP under appropriate assumptions.
The uniqueness may fail if $\D(\theta)\cap G\ne\emptyset$
as in this case any point from $\D(\theta)\cap G$ is an IOP.
Recall that such positions are trivially winning for the evader
and we do not consider them.
The existence may fail if all players' speeds are equal
and $G$ is unbounded.
This case is treated in Section \ref{sec:noncompact}.

\begin{lemma}\label{l:uniqueness}
Let $\theta$ be a position such that $\D(\theta)\cap G = \emptyset$
and there exists an IOP for $\theta$.
Then $\dist(\D(\theta),G)>0$ and the IOP is unique.
\end{lemma}

\begin{proof}
The first claim follows from \eqref{eq:IOP}
since $x^*\notin G$ and $G$ is a closed set.

To prove the uniqueness,
suppose to the contrary that $x_1$ and $x_2$
are two distinct IOP.
Let $D=\D(\theta)$,
$D_i=\D_i(\theta)$ for $i=1,\dots,n$,
and $x_0=\frac{x_1+x_2}2$.
Since  $D$ and $G$ are convex, $x_0\in D$
and $\dist(\cdot,G)$ is a convex function.
Therefore
$$
 \dist(x_0,G) \le \max\{\dist(x_1,G),\dist(x_2,G) \}
 = \dist(D,G) ,
$$
hence $x_0$ is an IOP as well.

On the other hand, the strict convexity of $D_i$
(see Lemma \ref{l:strict convexity})
implies that $x_0\in D_i^\circ$ for all $i$.
Let $y_0$ be a nearest point to $x_0$ in $G$
and pick $x'\in [x_0,y_0]\setminus\{x_0\}$
sufficiently close to $x_0$
so that $x'\in D_i^\circ$ for all $i$.
Since $\Omega$ is convex and $G\subset\Omega$,
we have $x'\in\Omega$ and hence $x'\in D$.
However $\dist(x',G) < \dist(x_0,G)$,
thus $x_0$ is not an IOP, a contradiction.
\end{proof}

\begin{lemma}\label{l:existence}
Assume that the game parameters satisfy
at least one of the following conditions:
\begin{enumerate}
 \item[{\rm(C1)}] $G$ is bounded, or
 \item [{\rm(C2)}] $q_i>1$ for at least one $i\in\{1,\dots,n\}$.
\end{enumerate}
Then for every position $\theta$
where $E$ is not captured
there exists an IOP.
\end{lemma}

\begin{proof}
If $q_i>1$ for some $i$,
then the respective region $\D_i(\theta)$ from \eqref{eq:Di}
is bounded.
This follows from Lemma \ref{l:apollonius intersection}
since Apollonius regions for $q>1$ are balls.
By \eqref{eq:combinedD} it follows that $\D(\theta)$
is bounded if (C2) holds.
Thus the assumptions of the lemma imply that
at least one of the sets $\D(\theta)$ and $G$ is bounded.

Since $E$ is not captured in $\theta$,
we have $\D(\theta)\ne\emptyset$.
Thus both $\D(\theta)$ and $G$ are nonempty closed sets,
and at least one of them is bounded and hence compact.
By compactness the distance between $\D(\theta)$ and $G$
is realized by a pair of points $x^*\in \D(\theta)$ and $y^*\in G$.
The point $x^*$ is the desired IOP.
\end{proof}

\begin{remark}
Under the assumptions of Lemma \ref{l:existence}
and Lemma \ref{l:uniqueness}
the IOP is a continuous function of a position.
This follows from its uniqueness via a compactness argument.
However this function may fail to be locally Lipschitz.
A counter-example can be constructed
for a game with two pursuers in
$\Omega=\R^2$ and $G$ being a single point.

Indeed, one can arrange a position $\theta=(e,p_1,p_2)$
in such a way that the IOP is an intersection point
of the Cartesian ovals
$\partial\D_1(\theta)$ and $\partial\D_2(\theta)$
and the angle of intersection of the ovals is arbitrarily small.
Furthermore, there is a convergent sequence of such positions
such that the angles go to zero and
in the limit the IOP is a point of tangency of two ovals.
At each position from the sequence the IOP is differentiable
but the norm of the derivative goes to infinity
as the angle goes to zero.
Hence there is no local Lipschitz continuity
near the limit position.
\end{remark}

\subsection{The IOD and the pursuers' strategy}\label{sec:strategy}

Lemma \ref{l:existence} shows that
the Isaacs' geometric method is well-defined
if the compactness conditions (C1) or (C2) are satisfied.
To cover the cases when they are not satisfied,
we adjust the method as follows.
From a position that has no IOP,
all pursuers should travel in the same direction,
called the \textit{Isaacs optimum direction} (IOD),
which can be thought of as the direction to a
point at infinity where the IOP ``has escaped''.

In order to define the IOD we need the notion
of the asymptotic cone of a convex set,
also known as the recession cone, see e.g.~\cite[\S8]{R70}.
For a nonempty closed convex set $A\subset\R^d$
and any $x_0\in A$,
the asymptotic cone $A_\infty$ is the set of all vectors $v\in\R^d$
such that the half-line $\{x_0+sv:s\ge 0\}$ is contained in~$A$.
This definition does not depend on the choice of $x_0$
and $A_\infty$ is a convex cone,
see e.g.\ \cite[Theorems 8.1 and~8.3]{R70}.

\begin{definition}\label{d:IOD}
Let $\theta$ be a position with no IOP.
A vector $u\in\R^d$ is an
\textit{Isaacs optimum direction} (IOD)
for $\theta$ if
$\|u\|=1$
and $u\in D(\theta)_\infty \cap G_\infty$.
\end{definition}

The IOD exists and is unique for every position with no IOP.
We prove the existence in the next lemma
and the uniqueness in the next section,
see Lemma~\ref{l:IOD uniqueness}.

\begin{lemma}\label{l:IOD existence}
Let $\theta$ be a position
where $E$ is not captured
and there is no IOP.
Then there exists an IOD for $\theta$.
\end{lemma}

\begin{proof}
Pick a sequence $\{x_m\}\subset \D(\theta)$
such that $\dist(x_m,G) \to \dist(\D(\theta),G)$ as $m\to\infty$.
Note that $\|x_m\|\to\infty$
as otherwise a partial limit of $\{x_m\}$ would be an IOP for~$\theta$.
Passing to a subsequence we may assume
that there exists a limit
$u=\lim_{m\to\infty}\frac{x_m}{\|x_m\|}$.
We are going to show that $u$ is an IOD for $\theta$.

Fix $x_0\in\D(\theta)$.
Since $\|x_m\|\to\infty$, the segments
$[x_0,x_m]$ converge to the half-line $\{x_0+su:s\ge 0\}$.
Since $\D(\theta)$ is convex and closed,
this half-line is contained in $\D(\theta)$.
Therefore $u\in \D(\theta)_\infty$.

Let $y_m$ be the point of $G$ nearest to $x_m$ ($m=1,2,\dots$).
Since $\|x_m\|\to\infty$ and the distances $\|x_m-y_m\|$
are bounded, we have
$$
  \lim_{m\to\infty}\frac{y_m}{\|y_m\|}
  = \lim_{m\to\infty}\frac{x_m}{\|x_m\|} = u .
$$
Similarly to the above,
fix $y_0\in G$ and observe that the segments $[y_0,y_m]$
converge to the half-line $\{y_0+su:s\ge 0\}$,
therefore $u\in G_\infty$.
Since $\|u\|=1$, $u\in \D(\theta)_\infty$ and $u\in G_\infty$,
we conclude that
$u$ is an IOD for $\theta$.
\end{proof}

Lemma \ref{l:IOD existence} implies that any position $\theta$
falls under exactly one of the three cases:
either $E$ is captured, or there is an IOP, or there is an IOD.
Note that the evader's winning positions where
$\D(\theta)\cap G\ne\emptyset$ belong to the second case.
Now we give a formal definition of the discrete Isaacs' method.

\begin{definition}\label{d:strategy}
Let $\{t_k\}_{k=0}^\infty$
be an increasing sequence  going to infinity and
$$
 \Gamma(t) = (e(t), p_1(t), \dots, p_n(t)),
 \qquad t\ge t_0,
$$
a game trajectory.
We say that in this trajectory the pursuers \textit{follow
the discrete Isaacs' method with break points $\{t_k\}$}
if their motion on every time interval $[t_k,t_{k+1}]$
is given by
\begin{equation}\label{eq:p_i(t)}
  p_i(t) = p_i(t_k) + v_{P_i} (t-t_k) u_{i,k}^*,
  \qquad t_k\le t \le t_{k+1}, \quad
  i=1,\dots,n,
\end{equation}
where $u_{i,k}^*\in\R^d$ is a unit vector constructed
from the position $\theta_k=\Gamma(t_k)$ as follows:
\begin{enumerate}
\item
If there is an IOP $x^*_k$ for $\theta_k$ then
$
  u_{i,k}^* = \frac{x_k^*-p_i(t_k)}{\|x_k^*-p_i(t_k)\|}
$.
\item
If there is no IOP for $\theta_k$ then
$u_{i,k}^*=u_k^*$ where $u_k^*$ is an IOD for $\theta_k$.
\end{enumerate}
If the game terminates,
\eqref{eq:p_i(t)} applies only to $t\le\Tfin(\Gamma)$.
\end{definition}

Lemma \ref{l:IOD existence} implies that the vectors $u_{i,k}^*$ exist,
hence the pursuers can follow
the above strategy in $\R^d$.
If the time interval $t_{k+1}-t_k$ is too large,
the rule \eqref{eq:p_i(t)}
may lead a pursuer outside the playing field $\Omega$.
However this does not happen if the condition
\eqref{eq:stepbound} from Theorem \ref{thm:main}
is satisfied.
Indeed, if there in no IOP then $p_i(t)$ belongs
to the ray $\{p_i(t_k) + u_k^*\}$, which is contained in $\Omega$
since $u_k^*\in\D(\theta_k)_\infty\subset\Omega_\infty$.
In the case when an IOP exists, the assumption
\eqref{eq:stepbound} and the fact that $\|u_{i,k}^*\|=1$
imply that
$$
 \|p_i(t) - p_i(t_k)\| \le v_{P_i}(t_{k+1}-t_k) \le r_i
$$
for all $t\in[t_k,t_{k+1}]$.
On the other hand, \eqref{eq:ball outside} implies that
$\|x_k^*-p_i(t_k)\|>r_i$.
Hence $p_i(t)\in[p_i(t_k),x_k^*]$ for all $t\in[t_k,t_{k+1}]$.
By the convexity of $\Omega$ it follows that $p_i(t)\in\Omega$.

Thus, under the assumptions of Theorem \ref{thm:main},
the pursuers can follow the discrete Isaacs' method
as long as the game continues.
By Lemma \ref{l:uniqueness} and Lemma \ref{l:IOD uniqueness}
the pursuers' motion
is uniquely determined by the initial position and the evader's
motion as long as the dominance region and $G$ are disjoint.
The proof of Theorem~\ref{thm:main}
shows that this disjointness is
preserved throughout the game if it holds in the initial position.

\section{Monotonicity lemma and the compact case}\label{sec:mainproof}

The next geometric lemma is the key idea of the proof.
In the game context it can be interpreted as follows.
Consider a game with a single pursuer
and a position $\theta$ where the evader is not captured.
Let the pursuer head itself towards
any point $x_0\in\partial\D(\theta)$
and move in this direction along a straight line
no further than the capture radius.
Then, no matter how the evader moves,
the dominance region in the resulting position stays beyond
the tangent hyperplane to $\partial\D(\theta)$ at~$x_0$.

\begin{lemma}\label{l:pushD}
Let $q,r,e,p$ be as in Definition \ref{d:Dqr},
$D=D_{q,r}(e,p)$ and $x_0\in\partial D$.
Let $p',e'\in\R^d$ be such that
$p' \in [p, x_0]$, $\|p' - p\| \le r$ and
\begin{equation}\label{eq:e' bound}
 \|e'-e\| \le q^{-1} {\|p'-p\|} .
\end{equation}
Let $H$ be the closed half-space bounded by
the tangent hyperplane to $\partial D$ at $x_0$
and containing~$D$.
Then
\begin{equation}\label{eq:pushD}
    D_{q,r}(e',p') \subset H
\end{equation}
provided that $\|p'-e'\|>r$.
\end{lemma}

\begin{proof}
First we apply Lemma \ref{l:tangent sphere}
and obtain that
\begin{equation}\label{eq:sphere in halspace}
A_q(e,y_0) \subset H
\end{equation}
where $y_0$ is the point from $[p,x_0]$ such that $\|p-y_0\|=r$.
We are going to show that
\begin{equation}\label{eq:pushD goal}
  D_{q,r}(e',p') \subset A_q(e,y_0) .
\end{equation}

Pick any $x \in D_{q,r}(e',p')$.
By the definition of $D_{q,r}(e',p')$ we have
$$
    \|x - p'\| \ge q\,\|x - e'\| + r.
$$
On the other hand,
$$
  \|x - p'\| \le \|x - y_0\| + \|y_0 - p'\|
  = \|x - y_0\| + r - \|p'-p\| .
$$
by the triangle inequality, the construction of $y_0$
and the assumptions on~$p'$.
Combining the last two inequalities yields that
\begin{equation}\label{eq:pushDaux1}
 \|x-y_0\| \ge q\,\|x - e'\| + \|p'-p\| .
\end{equation}
We estimate the term $q\,\|x - e'\|$
with the triangle inequality and the assumption \eqref{eq:e' bound}:
$$
 q\,\|x - e'\| \ge q \,(\|x - e\| - \|e-e'\|)
 \ge  q \,\|x - e\| - \|p'-p\| .
$$
Plugging this into \eqref{eq:pushDaux1}
yields that
$\|x - y_0\| \ge q\,\|x - e\|$,
thus $x\in A_q(e,y_0)$.
Since $x$ is an arbitrary point from $D_{q,r}(e',p')$,
we have proven \eqref{eq:pushD goal}.
Now \eqref{eq:pushD goal} and \eqref{eq:sphere in halspace}
imply \eqref{eq:pushD} and the lemma follows.
\end{proof}

The next lemma is a one-step version
of the Theorem \ref{thm:main} in the case
when an IOP exists.
It essentially says that the evader cannot improve its standings
while the pursuers are on their paths
between break points of the discrete Isaacs' method.

\begin{lemma}[one-step monotonicity]
\label{l:onestep}
Let $\theta=(e,p_1,\dots,p_n)$ be a game position
such that $\D(\theta)\cap G=\emptyset$,
$x^*$ an IOP for $\theta$,
and
\begin{equation}\label{eq:tau bound}
 0 \le \tau \le \min_{1\le i\le n} \frac {r_i}{q_i} .
\end{equation}
Let $\theta'=(e',p_1',\dots, p_n')$ be a position where
$$
 p_i' = p_i + q_i \tau \, \frac{x^*-p_i}{\|x^*-p_i\|},
 \qquad i=1,\dots,n,
$$
and $e'\in\Omega$ any point such that
$\|e'-e\| \le \tau$. Then
\begin{equation}\label{eq:onestep result}
 \dist(\D(\theta'),G) \ge \dist(\D(\theta),G) > 0.
\end{equation}
\end{lemma}

\begin{proof}
The second inequality in \eqref{eq:onestep result}
follows from Lemma \ref{l:uniqueness}.
We may assume that $E$ is not captured in $\theta'$
as otherwise $\D(\theta')=\emptyset$
and \eqref{eq:onestep result} is trivial.
For each $i=1,\dots,n$ let $D_i=\D_i(\theta)$ (see \eqref{eq:Di})
and define a set $H_i\subset\R^d$ as follows.
\begin{enumerate}
\item[(H1)]
If $x^*\in\partial D_i$ then $H_i$
is the closed half-space bounded by the hyperplane
tangent to $\partial D_i$ at $x^*$
and containing $D_i$ (see Figure \ref{fig:spnt}).
\item[(H2)]
If $x^*$ is an interior point of $D_i$ then $H_i=\R^d$.
\end{enumerate}

\begin{figure}[ht]
\centering
\includegraphics[scale=0.6]{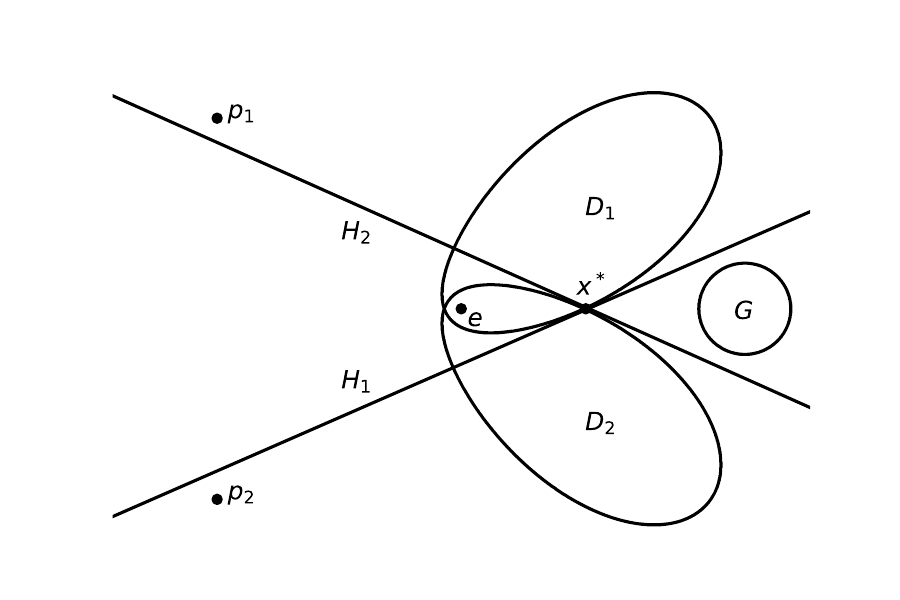}
\caption{Proof of Lemma \ref{l:onestep}}
\label{fig:spnt}
\end{figure}

Consider $i\in\{1,\dots,n\}$ falling under the case (H1).
Since $\|p_i-x^*\|> r_i$ by~\eqref{eq:ball outside}
and $\|p_i'-p_i\|=q_i\tau\le r_i$,
we have $p_i'\in[p_i,x^*]$.
Since $\|e'-e\| \le \tau = q_i^{-1}\|p_i'-p_i\|$,
the assumptions of Lemma \ref{l:pushD}
are satisfied for $p_i, p_i', x^*, q_i,r_i$ in place of
$p,p',x_0,q,r$, resp.
Applying Lemma \ref{l:pushD} to these data yields that
$$
  \D_i(\theta') = D_{q_i,r_i}(e',p_i') \subset H_i .
$$
In the case (H2) the same inclusion holds trivially since $H_i=\R^d$.
Thus $\D_i(\theta')\subset H_i$ for all~$i=1,\dots,n$.
By \eqref{eq:combinedD} it follows that
\begin{equation}\label{eq:D(theta') subset Q}
 \D(\theta') \subset Q := \Omega\cap \bigcap_{i=1}^n H_i.
\end{equation}
Note that $Q$ is a closed convex set and $\D(\theta)\subset Q$.
The latter implies that $Q^\circ\ne\emptyset$.

Define $\rho=\dist(\D(\theta),G)$
and let $U$ be the $\rho$-neighborhood of $G$:
$$
 U = \{ x\in \R^d : \dist(x,G) < \rho \} .
$$
Clearly $U$ is convex and $U\cap\D(\theta)=\emptyset$.
The assertion of the lemma is equivalent
to the relation $\D(\theta')\cap U=\emptyset$.

By the hyperplane separation theorem for convex sets
(see e.g.\ \cite[Theorem 11.3]{R70}),
there is a hyperplane $S\subset\R^d$ separating
$U$ and $\D(\theta)$.
Note that $x^*\in S$ since $x^*\in\overline U$ and $x^*\in\D(\theta)$.
Let $S^+$ be the closed half-space
bounded by $S$ and containing $\D(\theta)$.
Then $U\subset\R^d\setminus S^+$ since $U$ is open.

We are going to show that
$Q \subset S^+$.
Suppose the contrary and pick $x\in Q^\circ \setminus S^+$.
Such a point $x$ exists
since $Q$ is a convex set with a nonempty interior.
Let $v=x-x^*$.

For each $i=1,\dots,n$
there exists $\delta_i>0$ such that $x^*+\delta v\in D_i$
for all $\delta\in(0,\delta_i]$.
Indeed, in the case (H1) the existence of $\delta_i$
follows from the smoothness of $\partial D_i$,
the definition of $H_i$
and the fact that $x\in Q^\circ\subset H_i^\circ$.
In the case (H2) pick any $\delta_i$ such that
$B_{\delta_i}(x^*)\subset D_i$.

Let $\delta=\min\{1,\delta_1,\dots,\delta_n\}$ and $x'=x^*+\delta v$.
Then $x'\in D_i$ for all $i=1,\dots,n$
by the choice of $\delta_i$,
and $x'\in \Omega$ since
$x'\in[x^*,x]$ and $\Omega$ is convex.
By \eqref{eq:combinedD} it follows that $x'\in \D(\theta)$,
but on the other hand $x'\in\R^d\setminus S^+$,
contrary to the fact that $\D(\theta)\subset S^+$.
This contradiction shows that $Q \subset S^+$.
This and \eqref{eq:D(theta') subset Q} imply that
$\D(\theta')\subset S^+$.
Therefore $\D(\theta')\cap U=\emptyset$ and the lemma follows.
\end{proof}

\subsection*{Proof of Theorem \ref{thm:main} in the compact case}
Here we prove the theorem assuming that one of the
conditions (C1) or (C2) from Lemma \ref{l:existence} is satisfied.
We assume without loss of generality that $v_E=1$
and $v_{P_i}=q_i$ for all $i$.
The assumption \eqref{eq:stepbound} of
Theorem \ref{thm:main} then takes the form
\begin{equation}\label{eq:stepbound1}
    0 < t_{k+1} - t_k < \min_{i=1,\dots,n} \frac{r_i}{q_i},
    \qquad k = 0,1,\dots .
\end{equation}
Let $\Gamma(t)$, $t\ge t_0$,
be a game trajectory as in Definition \ref{d:strategy}.
By Lemma \ref{l:existence},
only the IOP case of  Definition \ref{d:strategy}
occurs in~$\Gamma$.
Let $D_0=\D(\Gamma(t_0))$ and $t_*=\Tfin(\Gamma)$.
We are going to show that
\begin{equation}\label{eq:main goal}
 \dist(\D(\Gamma(t)), G) \ge \dist(D_0, G) > 0
\end{equation}
for all $t\in[t_0,t_*)$.
The second inequality in \eqref{eq:main goal}
follows from Lemma \ref{l:uniqueness}.

Suppose that \eqref{eq:main goal} holds for $t=t_k$.
Fix $t\in [t_k,t_{k+1}]$ such that $t<t_*$
and let $\tau=t-t_k$.
Since $v_E=1$, we have $|e(t)-e(t_k)|\le\tau$.
By \eqref{eq:stepbound1},
$\tau$ satisfies the assumption \eqref{eq:tau bound}
of Lemma \ref{l:onestep}.
Thus Lemma \ref{l:onestep} applies to
$\theta=\Gamma(t_k)$ and $\theta'=\Gamma(t)$.
This yields that
$$
 \dist(\D(\Gamma(t)), G) \ge \dist(\D(\Gamma(t_k)), G)
 \ge \dist(D_0, G)
$$
where the second inequality follows from \eqref{eq:main goal}
for $t=t_k$.

Thus \eqref{eq:main goal} extends from $t=t_k$ to
all $t\in [t_k,t_{k+1}]$ such that $t<t_*$.
By induction it follows that \eqref{eq:main goal}
holds for all $t\in[t_0,t_*)$.
Since $e(t)\in\D(\Gamma(t))$ as long as $E$ is not captured,
\eqref{eq:main goal} implies that
the assertion \eqref{eq:mainthm} of Theorem \ref{thm:main}
holds for all $t\in[t_0,t_*)$.
By continuity it holds for $t=t_*$ as well
(if $t_*<\infty$).
This proves Theorem~\ref{thm:main}
under the assumptions of Lemma \ref{l:existence}.
\qed

\section{Non-compact case}\label{sec:noncompact}

In this section we consider the case when
the compactness conditions from Lemma \ref{l:existence}
are not satisfied, in particular $q_i=1$ for all~$i$.
After some technical preliminaries,
we prove  the uniqueness of the IOD 
in Lemma \ref{l:IOD uniqueness}.
Then in Lemma \ref{l:noncompact onestep} we obtain
an analogue of Lemma \ref{l:onestep}
in the IOD case of the strategy (see Definition \ref{d:strategy}).
Then we finish the proof of Theorem \ref{thm:main}.

Since $q_i=1$ for all $i$,
the definition \eqref{eq:Dtheta}
of the dominance region takes the form
\begin{equation}\label{eq:simpleD}
 \D(\theta) = \{x\in\Omega:
 \|x-p_i\| \ge \|x-e\| + r_i
 \text{ for all $i=1,\dots,n$} \}
\end{equation}
provided that $E$ is not captured in $\theta=(e,p_1,\dots,p_n)$.

\begin{notation}
For a unit vector $u\in\R^d$ and $x,y\in\R^d$
we denote by $h_u(x,y)$ the distance from $x$
to the straight line $\{y+su:s\in\R\}$.
\end{notation}

\begin{lemma}\label{l:distdiff}
Let $u\in\R^d$ be a unit vector and $e,p,x_0\in\R^d$.
Let $x(s) = x_0 + su$ for all $s\in\R$.
Then
\begin{equation}\label{eq:distdiff}
  \lim_{s\to+\infty}(\|x(s) - p\| - \|x(s) - e \|)
  = \langle u, e-p \rangle .
\end{equation}
If in addition $h_u(e,x_0) < h_u(p,x_0)$ then
there exists $s_0\in\R$ such that
for all $s>s_0$,
$$
 \|x(s)-p\| - \|x(s)-e\| > \langle u, e-p \rangle .
$$
\end{lemma}

\begin{remark}
In $\R^2$, the second claim of Lemma \ref{l:distdiff}
is equivalent to the following visually obvious fact:
if a straight line $\{x(s)\}$ is parallel to an asymptote
of a hyperbola with foci at $e$ and $p$,
and if this line is closer to $e$ than to $p$,
then it crosses the hyperbola branch containing $e$.
\end{remark}

\begin{proof}[Proof of Lemma \ref{l:distdiff}]
Let $a=h_u(e,x_0)$, $b=h_u(p,x_0)$ and $c=\langle u, e-p \rangle$.
Without loss of generality we assume that
$x_0$ is the projection of $e$ on the straight line $\{x_0+su:s\in\R\}$.
Then the projection of $p$
on that line is the point $x_1=x_0-cu$.
Observe that $\|e-x_0\|=h_u(e,x_0)=a$ and  $\|p-x_1\|=h_u(p,x_0)=b$.
By the Pythagorean Theorem it follows that
$$
 \|x(s) - e\|^2 = \|x(s)-x_0\|^2 + \|e-x_0\|^2 = s^2+a^2
$$
and
$$
 \|x(s) - p\|^2 = \|x(s)-x_1\|^2 + \|p-x_1\|^2 = (s+c)^2+b^2
$$
since $x(s)-x_0 = su$ and $x(s)-x_1 = (s+c)u$.
Therefore
$$
 \|x(s)-p\| - \|x(s)-e\|
 = \frac {\|x(s)-p\|^2 - \|x(s)-e\|^2} {\|x(s)-p\| + \|x(s)-e\|}
 = \frac {2cs + c^2 +b^2 - a^2} {\sqrt{(s+c)^2+b^2} + \sqrt{s^2+a^2}} .
$$
We rewrite the square roots as
$$
 \sqrt{s^2+a^2} = s + \delta_1(s)
 \quad\text{and}\quad
 \sqrt{(s+c)^2+b^2} =  s + c + \delta_2(s)
$$
where
$$
 \delta_1(s) = \frac{a^2}{s+\sqrt{s^2+a^2}}
 \quad\text{and}\quad
 \delta_2(s) = \frac{b^2}{s+c+\sqrt{(s+c)^2+b^2}},
$$
provided that $s>0$ and $s+c>0$.
Then
$$
  \|x(s)-p\| - \|x(s)-e\|
  = \frac {2cs + c^2 +b^2 - a^2} {2s + c + \delta(s)}
$$
where $\delta(s) = \delta_1(s) + \delta_2(s)$.
Subtracting $c$ yields that
\begin{equation}\label{eq:distdiff1}
 \|x(s)-p\| - \|x(s)-e\| - c
 = \frac {b^2 - a^2 - c\delta(s)} {2s + c + \delta(s)}
\end{equation}
for all $s>\max\{0,-c\}$.
Clearly $\delta(s)\to 0$ as $s\to+\infty$.
Therefore the right-hand side of \eqref{eq:distdiff1}
goes to 0 as $s\to+\infty$,
and \eqref{eq:distdiff} follows.

Furthermore, the numerator in \eqref{eq:distdiff1}
converges to $b^2-a^2$ as $s\to+\infty$.
Hence if $a<b$ then the right-hand side of \eqref{eq:distdiff1}
is positive for all sufficiently large $s$.
This implies the second claim of the lemma.
\end{proof}

\begin{lemma}\label{l:backp}
Let $u$ be an IOD for a position $\theta=(e,p_1,\dots,p_n)$.
Then
$$
  \langle u, e-p_i \rangle \ge r_i
$$
for all $i=1,\dots,n$,
and this inequality turns to equality for at least one~$i$.
\end{lemma}

\begin{proof}
Since $u\in \D(\theta)_\infty$ and $e\in \D(\theta)$,
the half-line $\{e+su:s\ge 0\}$ is contained in $\D(\theta)$.
This and  \eqref{eq:simpleD} imply that
$$
 \| (e + su) - p_i\| - \|(e + su) - e\| \ge r_i, \qquad i=1,\dots,n.
$$
for all $s\ge 0$.
By Lemma \ref{l:distdiff} it follows that
$\langle u, e-p_i \rangle \ge r_i$ for all $i$.

It remains to prove that $\langle u, e-p_i \rangle = r_i$
for at least one $i\in\{1,\dots,n\}$.
Suppose the contrary, then
$\langle u, e-p_i \rangle > r_i$ for all $i$.
Pick $x_0\in G$ and define $x(s)=x_0+su$ for all $s\ge 0$.
Since $u\in G_\infty$, the half-line $\{x(s)\}_{s\ge 0}$
is contained in~$G$.
By Lemma \ref{l:distdiff},
$$
 \lim_{s\to+\infty}(\|x(s) - p_i\| - \|x(s) - e \|)
 = \langle u, e-p_i \rangle > r_i
$$
for all $i$.
Therefore
$$
 \|x(s)-p_i\| - \|x(s)-e\| > r_i
$$
for all sufficiently large $s$ and all~$i$.
By \eqref{eq:simpleD} it follows that
$x(s)\in \D(\theta)$ for all sufficiently large $s$.
This contradicts the facts that $x(s)\in G$
and $\D(\theta)\cap G=\emptyset$.
\end{proof}

%

\begin{lemma}\label{l:IOD uniqueness}
There exists at most one IOD for every position.
\end{lemma}

\begin{proof}
Suppose to the contrary that $u_1$ and $u_2$
are distinct IOD for a position $\theta$.
By Lemma \ref{l:backp} we have
$\langle u_1, e-p_i\rangle \ge r_i$
and
$\langle u_2, e-p_i\rangle \ge r_i$
for all~$i$. Hence
\begin{equation}\label{eq:IOD uniqueness 1}
\langle u_1+u_2, e-p_i\rangle \ge 2r_i > 0
\end{equation}
for all $i$.
In particular this implies that $u_1+u_2\ne 0$.
Let $u_0 = \frac{u_1+u_2}{\|u_1+u_2\|}$
and observe that $u_0$ is an IOD for~$\theta$
(see Definition \ref{d:IOD})
since $\D(\theta)_\infty \cap G_\infty$ is a convex cone.
Since $\|u_1\|=\|u_2\|=1$ and $u_1\ne u_2$, we have
$\|u_1+u_2\| < 2$.
This and \eqref{eq:IOD uniqueness 1} imply that
$
 \langle u_0, e-p_i\rangle \ge \frac{2r_i}{{\|u_1+u_2\|}} > r_i
$
for all $i$. This contradicts the second claim of Lemma \ref{l:backp}.
\end{proof}

The next lemma is an analogue of Lemma \ref{l:onestep}
for positions with no IOP.

\begin{lemma}\label{l:noncompact onestep}
Let $\theta=(e,p_1,\dots,p_n)$ be a position where
$E$ is not captured and there is no IOP.
Let $u$ be the IOD for $\theta$
and
\begin{equation}\label{eq:tau strict bound}
 0 < \tau < \min_{1\le i \le n} r_i .
\end{equation}
Let $\theta'=(e',p_1',\dots, p_n')$ be a position where
$p_i' = p_i + \tau u$ for all $i$
and $e'\in\Omega$ any point such that
$\|e'-e\| \le \tau$.
Let $\Delta=\dist(\D(\theta),G)$.
Then
\begin{enumerate}
\item
$\dist(\D(\theta'),G) \ge \Delta$,
moreover in the case of equality
the distance in the left-hand side is not attained.
In particular $\D(\theta')\cap G=\emptyset$.
\item
If $\dist(e',G) \le \Delta$ then
$E$ is captured in $\theta'$ and moreover
$\|e'-p_i'\|<r_i$
for some $i\in\{1,\dots,n\}$.
\end{enumerate}
\end{lemma}

\begin{proof}
Define
$$
 \wt G = \{x \in \Omega : \dist(x, G) \le \Delta \}.
$$
The set $\wt G$ is convex and closed.
Since there is no IOP for $\theta$, the distance $\Delta$
between $\D(\theta)$ and $G$ is not attained,
therefore $\D(\theta)\cap\wt G=\emptyset$.
We proceed in several steps.

\medskip
\textbf{Step 1.}
We show that for every $x_0\in\wt G$ there exists
an index $i\in\{1,\dots,n\}$
such that
\begin{equation}\label{eq:noncomp1}
 \langle u, e-p_i\rangle = r_i
\end{equation}
and
\begin{equation}\label{eq:noncomp2}
 h_u(p_i,x_0) \le h_u(e,x_0) .
\end{equation}

Suppose the contrary, then by Lemma \ref{l:backp}
for every $i$ one has either $\langle u, e-p_i\rangle > r_i$
or $\langle u, e-p_i\rangle = r_i$ and $h_u(p_i,x_0) > h_u(e,x_0)$.
In both cases Lemma \ref{l:distdiff} implies that
there exists $s_i\in\R$ such that for all $s>s_i$,
\begin{equation}\label{eq:noncomp3}
\|x(s)-p_i\| - \|x(s)-e\| >  r_i
\end{equation}
where $x(s)=x_0+su$.
Observe that $u\in\wt G_\infty$ since $u\in G_\infty$
and $G\subset\wt G$.
Hence the half-line $\{x(s):s\ge 0\}$ is contained in $\wt G$.
Since $\wt G\subset\Omega$,
\eqref{eq:noncomp3} and \eqref{eq:simpleD}
imply that $x(s)\subset \D(\theta)\cap\wt G$
for any $s>\max \{s_1,\dots,s_n\}$,
contrary to the fact that $\D(\theta)\cap\wt G=\emptyset$.
This proves the claim of Step~1.

\medskip
\textbf{Step 2.}
We show that for every $x_0\in\wt G$ there exists $i\in\{1,\dots,n\}$
such that
\begin{equation}\label{eq:noncomp4}
 \|x_0-p_i'\| < \|x_0-e'\| + r_i .
\end{equation}

Indeed, let $i$ be the index from Step 1.
Consider a point $p_i'' = p_i + r_iu$ and note that
\begin{equation}\label{eq:noncomp5}
  \|p_i'' - p_i'\| = r_i - \tau
\end{equation}
by \eqref{eq:tau strict bound}.
The definition of $p_i''$ and \eqref{eq:noncomp1} imply that
$\langle u, e-p_i''\rangle = 0$.
Hence $e$ and $p_i''$ have the same projection
on the line $\{x_0+su:s\in\R\}$.
Denote this projection by $x_1$,
then $\|e-x_1\| = h_u(e,x_0)$ and
$\|p_i''-x_1\| = h_u(p_i'',x_0) = h_u(p_i,x_0)$.
By the Pythagorean Theorem,
$$
 \|x_0-e\|^2
 = \|x_0-x_1\|^2 + \|e-x_1\|^2
 = \|x_0-x_1\|^2 + h_u(e,x_0)^2
$$
and
$$
 \|x_0-p_i''\|^2
 = \|x_0-x_1\|^2 + \|p_i''-x_1\|^2
 = \|x_0-x_1\|^2 + h_u(p_i,x_0)^2 .
$$
By \eqref{eq:noncomp2} it follows that $\|x_0-p_i''\| \le \|x_0-e\|$.
Therefore,
by the triangle inequality and the assumption $\|e'-e\|\le\tau$,
$$
\|x_0-p_i''\| \le \|x_0-e\| \le \|x_0-e'\| + \|e'-e\|
\le  \|x_0-e'\| + \tau .
$$
This and the triangle inequality
\begin{equation}\label{eq:noncomp6}
 \|x_0-p_i'\| \le \|x_0-p_i''\| + \|p_i'-p_i''\|
\end{equation}
imply that
\begin{equation}\label{eq:noncomp7}
\|x_0-p_i'\|
\le \|x_0-e'\| + \tau + \|p_i'-p_i''\|
= \|x_0-e'\| + r_i
\end{equation}
where the last identity follows from \eqref{eq:noncomp5}.
To finish Step 2 it remains to rule out
the case of equality in \eqref{eq:noncomp7}.

Suppose that \eqref{eq:noncomp7} turns to equality,
then \eqref{eq:noncomp2} and \eqref{eq:noncomp6}
turn to equalities as well.
The equality in \eqref{eq:noncomp6} implies that
$x_0$, $p_i'$ and $p_i''$ lie on a straight line in $\R^d$.
Denote this line by $\ell$ and observe that
$$
 \ell = \{x_0 + su : s\in\R\} = \{p_i + su : s\in\R\}
$$
since $p_i''-p_i' = (r_i-\tau)u \ne 0$
(here we use the strict inequality in \eqref{eq:tau strict bound}).
The equality in \eqref{eq:noncomp2} now implies that
$$
 h_u(e,x_0) = h_u(p,x_0) = \dist(p,\ell) = 0.
$$
Thus $e\in\ell$ and hence, by \eqref{eq:noncomp1}, $e=p_i+r_iu$.
Therefore $\|p_i-e\|=r_i$, so $E$ is captured in~$\theta$,
a contradiction.

\medskip
\textbf{Step 3.}
We prove the assertions of the lemma.

The first one is equivalent
to the relation $\D(\theta')\cap\wt G=\emptyset$.
Suppose that this is not the case and pick
$x_0\in\D(\theta')\cap\wt G$.
Let $i$ be the index from Step~2,
then \eqref{eq:noncomp4} and \eqref{eq:simpleD}
imply that $x_0\notin\D(\theta')$, a contradiction.

To prove the second assertion, suppose that $\dist(e',G)\le\Delta$,
then $e'\in\wt G$.
Applying the result of Step~2 to $x_0=e'$ yields that
$\|e'-p_i'\| < r_i$ for the respective index $i$.
This finishes the proof of Lemma \ref{l:noncompact onestep}.
\end{proof}

\subsection*{Proof of Theorem \ref{thm:main}}
The compact case is settled in Section \ref{sec:mainproof}.
It remains to prove the theorem in the case when
$q_i=1$ for all~$i$.
We assume without loss of generality that $v_{P_i}=v_E=1$
for all $i$.

Let $\Gamma(t)$, $t\ge t_0$,
be a game trajectory as in Definition \ref{d:strategy}.
Define $D_0=\D(\Gamma(t_0))$, $\theta_k=\Gamma(t_k)$,
$\Delta(t)=\dist(\D(\Gamma(t)),G)$ and $\Delta_0=\Delta(0)$.
The case $\Delta_0=0$ is possible but then
the distance between $D_0$ and $G$ is not attained
since $D_0\cap G = \emptyset$ by the assumptions of the theorem.
Let $t_*=\Tfin(\Gamma)$.

Similarly to the proof for the compact case in Section~\ref{sec:mainproof},
consider $k\in\mathbb Z_+$
and $t\in[t_k,t_{k+1}]$ such that $t<t_*$.
Assuming that $\D(\theta_k)\cap G=\emptyset$,
let $\tau=t-t_k$, $\theta=\theta_k$,
$\theta'=\Gamma(t)$.
If $\theta_k$ has an IOP, Lemma~\ref{l:onestep} applies
to these data in the same way as in Section~\ref{sec:mainproof}
and we conclude that $\Delta(t)\ge\Delta(t_k)>0$,
in particular $\D(\Gamma(t))\cap G=\emptyset$.
If $\theta_k$ has no IOP then Lemma \ref{l:noncompact onestep}
applies and its first assertion shows that
the same relations
$\D(\Gamma(t))\cap G=\emptyset$ and $\Delta(t)\ge\Delta(t_k)$ hold.
By induction it follows that
$\D(\Gamma(t))\cap G=\emptyset$ and $\Delta(t)\ge\Delta_0$
for all $t\in[t_0,t_*)$.
Since $e(t)\in \D(\Gamma(t))$
as long as $E$ is not captured,
the assertion \eqref{eq:mainthm}
of Theorem~\ref{thm:main} follows for all $t\in[t_0,t_*)$.
By continuity it holds for $t=t_*$ as well.

It remains to prove the strict inequality
\begin{equation}\label{eq:strict main}
 \dist(e(t),G) > \Delta_0
\end{equation}
assuming that the distance $\Delta_0$
between $D_0$ and $G$ is not attained.
With this assumption the above implications
of Lemma \ref{l:noncompact onestep} and Lemma \ref{l:onestep}
can be refined as follows:
for every $t\in[t_0,t_*)$ one has
either $\Delta(t)>\Delta_0$ or
$\Delta(t)=\Delta_0$ but the distance $\Delta_0$
between $\D(\Gamma(t))$ and $G$ is not attained.
In both cases \eqref{eq:strict main} follows
since $e(t)\in \D(\Gamma(t))$.
Thus \eqref{eq:strict main} holds for all $t\in[t_0,t_*)$.

It remains to show that \eqref{eq:strict main} holds
for $t=t_*$ if the distance between $D_0$ and $G$ is not attained.
Let $k$ be such that $t_*\in (t_k,t_{k+1}]$.
If $\Delta(t_k)>\Delta_0$,
the first assertion of the theorem applied to $t_k$
in place of $t_0$ implies that
$\dist(e(t_*),G) \ge \Delta(t_k) > \Delta_0$.
Otherwise, as shown above, $\Delta(t_k)=\Delta_0$
and the distance $\Delta_0$
between $\D(\Gamma(t_k))$ and $G$ is not attained.
The latter means that there is no IOP for $\theta_k$.
Then apply the second assertion of Lemma \ref{l:noncompact onestep}
to $\theta'=\Gamma(t_*)$ and obtain that
either $\dist(e(t_*),G)>\Delta_0$ or
$\|e(t_*)-p_i(t_*)\|<r_i$ for some $i\in\{1,\dots,n\}$.
The latter is impossible since by continuity
the equality $\|e(t)-p_i(t)\|=r_i$ would have occurred
for some $t\in(t_0,t_*)$ and the game would be over
before time~$t_*$.

\medskip

This finishes the proof of Theorem \ref{thm:main}.
We conclude the paper by an example showing
that the upper bound \eqref{eq:stepbound}
on the time intervals in Theorem \ref{thm:main}
cannot be increased in general,
and that the evader may have no optimal strategy
in the non-compact case.

\begin{example}\label{ex:longstep}
Consider a game where $\Omega=\R^2$,
$G$ is the horizontal coordinate axis,
there is single pursuer $P=P_1$ with capture radius $r_1=1$,
and $v_{P_1}=v_E=1$.
In this game any nonempty dominance region
is bounded by a branch of a hyperbola.
Consider a position $(e,p)$ where $e=(e_x,e_y)$,
$p=(p_x,p_y)$ and $p_y<e_y$.
A straightforward calculation shows that there are three cases:
\begin{enumerate}
\item
$|p_x-e_x|<1$. Then the hyperbola branch has a unique lowest point,
which is the IOP if it lies above $G$.
\item
$|p_x-e_x|=1$. Then the hyperbola has a horizontal asymptote
$\{ y = \frac{p_y+e_y}2 \}$ and the dominance region
lies above this asymptote.
Hence the position is winning for the pursuers if and only if
$p_y+e_y \ge 0$.
\item
$|p_x-e_x|>1$. Then the hyperbola branch crosses $G$,
hence the position is winning for the evader.
\end{enumerate}
Theorem \ref{thm:main} asserts that the discrete Isaacs' method
in this game works if the time intervals $t_{k+1}-t_k$
are less than~1.
Let the game start at $t_0=0$.

First consider a position where $p=(0,0)$ and $e=(0,3)$.
Here the IOP is located at $(0,2)$ and the geometric method
directs $P$ upwards.
Suppose that $P$ travels in this direction
for too long, namely for some time $t_1=1+\ep>1$.
Then $P$ arrives to the point $p'=(0,1+\ep)$ at time~$t_1$.
The evader can counter this by a horizontal movement
and arrive to $e'=(1+\ep,3)$ at time $t_1$.
The position $(e',p')$ fails under the 3rd case above,
so the evader wins.

Next, consider a position where $p=(0,-1)$ and $e=(1,1)$.
In this position $G$ is an asymptote of the hyperbola.
Hence the game value is zero but nevertheless
the position is winning for the pursuer.
Let the pursuer take the IOD,
which is in this case the vector $\overrightarrow{(1,0)}$,
and travel in this direction for some time $t_1<1$
until it arrives to $p'=(t_1,-1)$.
During the same time interval the evader can move to any
point $e'$ such that $|e'-e|\le t_1$.
If $e'=(1+t_1,1)$ then the position at time $t_1$
is a parallel translation of the initial one,
so essentially nothing has changed.
If $e'\ne (1+t_1,1)$ then the position $(e',p')$
falls under the 1st case above, so it has an IOP
and the game value for $(e',p')$ is strictly positive.
This shows that $E$ does not have an optimal strategy.
The only way for $E$ to keep the game value zero
is to move horizontally to the right at unit speed,
but then (if $P$ does not make a mistake)
the resulting game trajectory yields payoff 1 rather than~0.
\end{example}


\end{document}